\documentclass[11pt,a4paper,reqno]{amsart}
\usepackage[T1]{fontenc}
\usepackage{lmodern}
\usepackage{microtype}
\usepackage{amssymb,mathtools}
\renewcommand{\leq}{\leqslant}
\renewcommand{\geq}{\geqslant}
\usepackage[colorlinks=true,linkcolor=blue,citecolor=blue,urlcolor=blue]{hyperref}

\newtheorem{theorem}{Theorem}[section]
\newtheorem{proposition}[theorem]{Proposition}
\newtheorem{lemma}[theorem]{Lemma}
\newcommand{\R}{\mathbb{R}}
\newcommand{\dd}{\,\mathrm{d}}
\newcommand{\pscalDISPLAY}[2]{{\left\langle #1, #2 \right\rangle}}
\newcommand{\pscalINLINE}[2]{{\langle #1, #2 \rangle{\vphantom{\pscalDISPLAY{1}{1}}}}}
\newcommand{\pscal}[2]{{\mathchoice{\pscalDISPLAY{#1}{#2}}{\pscalINLINE{#1}{#2}}{\pscalINLINE{#1}{#2}}{\pscalINLINE{#1}{#2}}}}

\newcommand{\normDISPLAY}[1]{{\left\lVert #1 \right\rVert}}
\newcommand{\normINLINE}[1]{{\lVert #1 \rVert{\vphantom{\normDISPLAY{1}}}}}
\newcommand{\norm}[1]{{\mathchoice{\normDISPLAY{#1}}{\normINLINE{#1}}{\normINLINE{#1}}{\normINLINE{#1}}}}
\newcommand{\normt}[1]{{\lvert\mkern-1.5mu\lVert #1 \rVert\mkern-1.5mu\rvert{\vphantom{\normDISPLAY{1}}}}}

\author[J. Ricaud]{Julien Ricaud}
\address{Departamento de F\'{i}sica Matem\'{a}tica, Instituto de Investigaciones en Matem\'aticas Aplicadas y en Sistemas, Universidad Nacional Aut\'onoma de M\'exico, CP 04510, Ciudad de M\'exico, M\'exico}
\email{ricaud@iimas.unam.mx}

\title[Double-power NLS: Strict mass monotonicity up to the mass-critical exponent]{The double-power nonlinear Schr\"odinger equation:\\\makebox[\textwidth][c]{Strict mass monotonicity up to the mass-critical exponent}}

\begin{document}
\begin{abstract}
	We study the dependence on the Lagrange multiplier $\mu$ of the $L^2$-mass of positive solutions to the double-power nonlinear Schr\"odinger equation. For every dimension $d \geq 2$ and every pair of exponents $1 < q < p < \infty$ with $q \leq 1 + 4/d$, we prove strict mass monotonicity throughout the existence interval, thereby establishing the first part of Lewin and Rota~Nodari's conjecture~\cite{LewRot-20}. For the Thomas--Fermi--Dirac--von Weizs\"acker exponents, this proves the mass-monotonicity conjecture formulated by the author in~\cite{Ricaud-18}.
\end{abstract}

\maketitle
\tableofcontents

\section{Introduction}
We study the mass of positive solutions of the double-power nonlinear Schr\"odinger equation
\[
	-\Delta Q + c Q^p - Q^q = -\mu Q \qquad \text{in } \R^d\,.
\]
Here $d \geq 2$, $1 < q < p < \infty$, $c > 0$, and $\mu > 0$. By the rescaling
\[
	Q(x) \longmapsto c^{1/(p - q)} Q\left(c^{(q - 1)/(2 (p - q))} x\right),
\]
together with the corresponding parameter rescaling $\mu \mapsto c^{(q - 1)/(p - q)} \mu$, the sign of the mass derivative is preserved. We therefore work henceforth with the normalized equation
\begin{equation}\label{Eq_normalized_physical_equation}
	-\Delta u + u^p - u^q = -\mu u \qquad \text{in } \R^d\,.
\end{equation}

In the pure-power case, classical uniqueness results for positive radial solutions were obtained by Coffman~\cite{Coffman-72}, McLeod and Serrin~\cite{MclSer-87}, and Kwong~\cite{Kwong-89}. For competing powers, existence follows from Berestycki and Lions in $d \geq 3$~\cite{BerLio-83a} and Berestycki, Gallou\"et, and Kavian in $d = 2$~\cite{BerGalKav-83}. Radial symmetry up to translation follows from~\cite{GidNiNir-81}, radial uniqueness from~\cite{SerTan-00,Jang-10}, and non-degeneracy from~\cite{AdaShiWat-18}. We use the formulation of Lewin and Rota~Nodari~\cite[Theorem~2]{LewRot-20}: for $\mu > 0$, a positive decaying solution of~\eqref{Eq_normalized_physical_equation} exists precisely when $\mu < \mu_*(p, q)$, where $\mu_*(p, q)$ is given by~\eqref{Eq_existence_threshold} and is independent of $d$. Throughout this interval it is unique up to translations and non-degenerate.

We denote the centered positive radial solution by $u_\mu$ and set
\[
	M(\mu) \equiv M_d(\mu) \equiv M_{d, p, q}(\mu) := \norm{u_\mu}_{L^2(\R^d)}^2\,.
\]
By uniqueness at fixed $\mu$, positive solutions of prescribed mass $m$ for $\mu > 0$, counted up to translations, are in one-to-one correspondence with the roots of $M(\mu) = m$ in $(0, \mu_*(p, q))$. The dependence of $M$ on $\mu$ is relevant to the uniqueness of energy minimizers at fixed mass and to the orbital stability of the associated standing waves; see~\cite{LewRot-20,Weinstein-85,GriShaStr-87,GriShaStr-90}. Lewin and Rota~Nodari formulated a conjecture on the sign and zeros of $M'$ in different ranges of $d$, $p$, and $q$~\cite[Conjecture~2]{LewRot-20}. We establish the first part of this conjecture.

The first part of the conjecture concerns the range
\[
	q \leq 1 + \frac{4}{d}\,,
\]
in which Lewin and Rota~Nodari conjectured that $M'$ is strictly positive throughout the existence interval.
\begin{theorem}[Strict mass monotonicity]\label{Thm_strict_monotonicity}
	Let $d \geq 2$ and $1 < q < p < \infty$, with $q \leq 1 + 4/d$. Then,
	\[
		M'(\mu) > 0\,, \qquad \forall\, \mu \in (0, \mu_*(p, q)).
	\]
\end{theorem}

For a single focusing power $q$, the mass is proportional to $\mu^{2/(q - 1) - d/2}$ and is therefore constant at $q = 1 + 4/d$~\cite[Section~3.2]{LewRot-20}. At this exponent, Theorem~\ref{Thm_strict_monotonicity} reveals the stabilizing effect, at the level of the mass slope, of the higher-order defocusing nonlinearity.

The three-dimensional case of Theorem~\ref{Thm_strict_monotonicity} also appears in a recent preprint by Luo~\cite{Luo-26-arXiv}. Our proof uses a different approach and applies in every dimension $d \geq 2$. For the planar cubic-quintic equation, $(d, p, q) = (2, 5, 3)$, Carles and Sparber conjectured that all ground states are orbitally stable, motivated by numerical evidence that the mass increases along the ground-state branch~\cite{CarSpa-21}. A variational approach to mass monotonicity is proposed in the preprint~\cite{JiaWanXiaZhaZhu-25-arXiv}, but the passage from the auxiliary variational parameter to the Lagrange multiplier does not seem fully justified.

For the Thomas--Fermi--Dirac--von Weizs\"acker (TFDW) exponents $(d, p, q) = (3, 7/3, 5/3)$, Luo's three-dimensional result and Theorem~\ref{Thm_strict_monotonicity} both yield $M'(\mu) > 0$ throughout the existence interval. Since the mass map was shown in~\cite[Proposition~6]{Ricaud-18} to be surjective onto~$(0, \infty)$, either result establishes the strictly increasing bijection conjectured in~\cite[Conjecture~7]{Ricaud-18} and removes the corresponding hypothesis in~\cite[Theorem~8]{Ricaud-18}, thereby yielding exactly $N^3$ nonnegative periodic TFDW minimizers in the regime of that theorem.

The proof of Theorem~\ref{Thm_strict_monotonicity} relies on the nodal properties of a linear combination of two test functions used by Lewin and Rota~Nodari~\cite[Section~4.4]{LewRot-20}, established through the linearized equation and radial comparison estimates in Section~\ref{Sec_preliminaries}. Set
\begin{equation}\label{Eq_parameter_region_sigma}
	\sigma \equiv \sigma_{d, p, q} := d p + (d - 2) q - 2 (d + 1)\,.
\end{equation}
When $\sigma \geq 0$ (Proposition~\ref{Prop_region1}), the exponent condition determines the sign of a linearized identity obtained by testing, in contradiction with the nodal comparison. When $\sigma < 0$ (Proposition~\ref{Prop_region2}), we obtain the contradiction by pairing the derivative of a radial quotient with the radial Pohozaev quantity.

\section{Preliminaries}\label{Sec_preliminaries}
For $d \geq 2$ and $1 < q < p < \infty$, recall from~\cite[(3.3)]{LewRot-20} that
\begin{equation}\label{Eq_existence_threshold}
	\mu_*(p, q) = 2 \max_{s > 0} \left(\frac{s^{q - 1}}{q + 1} - \frac{s^{p - 1}}{p + 1}\right).
\end{equation}
For $0 < \mu < \mu_*(p, q)$, the profile $u_\mu$ is positive, strictly radially decreasing, and bounded by $1$; see~\cite[Theorem~2 and Lemma~7.1(3)]{LewRot-20}. The mass is continuously differentiable on $(0, \mu_*(p, q))$; see the text following (3.7) in~\cite{LewRot-20}. Moreover, $M'(\mu) > 0$ near $\mu_*(p, q)$ and $M(\mu) \to +\infty$ as $\mu \nearrow \mu_*(p, q)$ by~\cite[Theorem~4]{LewRot-20}. In particular,
\begin{equation}\label{Eq_no_zero_equivalence}
	M' > 0 \text{ on } (0, \mu_*(p, q))\quad\Longleftrightarrow\quad M' \text{ has no zero in } (0, \mu_*(p, q))\,.
\end{equation}

\subsection{Linearization and the mass derivative}

We collect the linearized identities and radial comparison results used in both exponent regions.

For fixed $1 < q < p < \infty$ and $0 < \mu < \mu_*(p, q)$, set
\[
	\kappa \equiv \kappa_{q, d} := \frac{4 - d (q - 1)}{2 (q - 1)} \quad \text{and} \quad \nu \equiv \nu_{p, q} := \frac{p - q}{q - 1}\,.
\]
Using the rescaling in~\cite[(3.8)]{LewRot-20}, define
\begin{equation}\label{Eq_rescaled_profile}
	\tilde{u}_\mu(x) := \mu^{-1/(q - 1)} u_\mu(x/\sqrt{\mu})\,.
\end{equation}

Following~\cite[(3.1)--(3.2)]{LewRot-20}, we define
\[
	g_\mu(s) := s |s|^{q - 1} - s |s|^{p - 1} - \mu s\,,
\]
so that~\eqref{Eq_normalized_physical_equation} reads $-\Delta u = g_\mu(u)$ for nonnegative $u$. We also define the rescaled nonlinearity
\[
	\tilde{g}_\mu(s) := \mu^{-q/(q - 1)} g_\mu(\mu^{1/(q - 1)} s) = s |s|^{q - 1} - \mu^\nu s |s|^{p - 1} - s\,,
\]
so that the normalized profile solves
\begin{equation}\label{Eq_normalized_equation}
	-\Delta \tilde{u}_\mu = \tilde{g}_\mu(\tilde{u}_\mu) \qquad \text{in } \R^d\,.
\end{equation}
By~\cite[Theorem~2]{LewRot-20}, it is the unique positive radial decaying solution centered at the origin. By a slight abuse of notation, $u_\mu(r)$ and $\tilde{u}_\mu(r)$ denote the respective radial profiles. Conversely,
\[
	u_\mu(r) = \mu^{1/(q - 1)} \tilde{u}_\mu(\sqrt{\mu}\,r)\,.
\]

For $s \geq 1$ and $\varphi \in L^s(\R^d)$, set
\[
	J_s(\varphi) := \norm{\varphi}_{L^s(\R^d)}^s\,.
\]
For the rescaled profile, we write
\[
	N_s(\mu) := J_s(\tilde{u}_\mu), \qquad \forall\,s \geq 1\,,
\]
and $N := N_2$. The physical mass $M$ and the rescaled moment $N$ satisfy
\[
	N(\mu) = \mu^{-\kappa} M(\mu)\,.
\]

The linearized operators at $u_\mu$ and $\tilde{u}_\mu$ are
\[
	\mathcal{L}_\mu = -\Delta - g_\mu'(u_\mu) \quad \text{and} \quad \widetilde{\mathcal{L}}_\mu = -\Delta - \tilde{g}_\mu'(\tilde{u}_\mu)\,.
\]
By~\cite[Theorem~2, (3.5)]{LewRot-20}, the kernel of $\mathcal{L}_\mu$ is spanned by the spatial derivatives of $u_\mu$, which are orthogonal to radial functions. Since its essential spectrum starts at $\mu > 0$, its radial restriction is invertible, as is that of $\widetilde{\mathcal{L}}_\mu$ by rescaling. Denote by $\mathcal{R}_\mu$ the inverse of $\widetilde{\mathcal{L}}_\mu$ on $L^2_{\mathrm{rad}}(\R^d)$. Using the radial resolvent formula of~\cite[(3.7)]{LewRot-20}, we introduce the auxiliary function
\begin{equation}\label{Def_Vmu}
	V_\mu := \frac{\kappa}2 \tilde{u}_\mu - \nu \mu^\nu \mathcal{R}_\mu(\tilde{u}_\mu^p).
\end{equation}

The proof of Theorem~\ref{Thm_strict_monotonicity} relies on the sign properties of $V_\mu$. As we shall see below, up to rescaling, $V_\mu$ is a linear combination of two of the test functions used in~\cite[Section~4.4]{LewRot-20}, namely $\partial_\mu u_\mu$ and $(x \cdot \nabla + d/2) u_\mu$.
\begin{lemma}\label{Lem_regularity}
	The functions $\tilde{u}_\mu$, $V_\mu$, and $x \cdot \nabla \tilde{u}_\mu$ belong to $H^2_{\mathrm{rad}}(\R^d) \cap C^\infty(\R^d)$. Moreover, $V_\mu(r) \to 0$ as $r \to \infty$.
\end{lemma}
\begin{proof}
	By~\cite[Theorem~2 and Lemma~7.1(4)]{LewRot-20}, the positive radial profile $\tilde{u}_\mu$ is bounded and decays exponentially together with its first radial derivative. The normalized equation then gives $\Delta \tilde{u}_\mu \in L^2(\R^d)$, hence $\tilde{u}_\mu \in H^2_{\mathrm{rad}}(\R^d)$. Local elliptic regularity, using positivity of the profile and smoothness of the powers on $(0, \infty)$, gives $\tilde{u}_\mu \in C^\infty (\R^d)$. In particular, $\tilde{u}_\mu^p \in L^2_{\mathrm{rad}}(\R^d)$. Since the bounded radial inverse $\mathcal{R}_\mu$ maps $L^2_{\mathrm{rad}}(\R^d)$ into $H^2_{\mathrm{rad}}(\R^d)$, and since the coefficients of $\widetilde{\mathcal{L}}_\mu$ and the source $\tilde{u}_\mu^p$ are smooth, standard interior elliptic regularity gives $\mathcal{R}_\mu(\tilde{u}_\mu^p) \in H^2_{\mathrm{rad}}(\R^d) \cap C^\infty (\R^d)$. Consequently $V_\mu \in H^2_{\mathrm{rad}}(\R^d) \cap C^\infty (\R^d)$, with $V_\mu(r) \to 0$ as $r \to \infty$ by radial $H^1$-decay.

	By exponential decay of $\tilde{u}_\mu'$, we have $x \cdot \nabla \tilde{u}_\mu \in L^2(\R^d)$. Applying the spatial dilation vector field $x \cdot \nabla$ to~\eqref{Eq_normalized_equation} and using $[\Delta, x \cdot \nabla] = 2\Delta$ gives
	\begin{equation}\label{Eq_linearized_dilation_identity}
		\widetilde{\mathcal{L}}_\mu(x \cdot \nabla \tilde{u}_\mu) = 2 (-\tilde{u}_\mu + \tilde{u}_\mu^q - \mu^\nu \tilde{u}_\mu^p) \in L^2(\R^d)\,.
	\end{equation}
	Since the potential in $\widetilde{\mathcal{L}}_\mu$ is bounded, $x \cdot \nabla \tilde{u}_\mu \in H^2_{\mathrm{rad}}(\R^d)$ as well. Its smoothness follows from that of $\tilde{u}_\mu$.
\end{proof}

The normalized equation and~\eqref{Eq_linearized_dilation_identity} yield
\begin{equation}\label{Eq_linearized_scaling_generator}
	\widetilde{\mathcal{L}}_\mu\left(\frac{\tilde{u}_\mu}{q - 1} + \frac12 x \cdot \nabla \tilde{u}_\mu\right) = -\tilde{u}_\mu + \nu \mu^\nu \tilde{u}_\mu^p\,.
\end{equation}
By Lemma~\ref{Lem_regularity}, this identity holds in $L^2_{\mathrm{rad}}(\R^d)$. The scaling relation for the linearized operators is
\begin{equation}\label{Eq_linearized_operators_scaling}
	\widetilde{\mathcal{L}}_\mu\left[\varphi\left(\frac{\cdot}{\sqrt\mu}\right)\right] (x) = \mu^{-1} (\mathcal{L}_\mu \varphi) \left(\frac{x}{\sqrt\mu}\right).
\end{equation}
Applying the radial inverse to~\eqref{Eq_linearized_scaling_generator} and using~\eqref{Def_Vmu} gives
\[
	V_\mu = -\mathcal{R}_\mu(\tilde{u}_\mu) - \frac12 \left( x \cdot \nabla + \frac d2 \right) \tilde{u}_\mu\,.
\]
Since $\mathcal{L}_\mu \partial_\mu u_\mu = -u_\mu$ (see~\cite[(3.7)]{LewRot-20}), the scaling relation~\eqref{Eq_linearized_operators_scaling} yields
\[
	\mu^{1/(q - 1)} V_\mu(\sqrt\mu\,x) = \mu \partial_\mu u_\mu(x) - \frac12 \left( x \cdot \nabla + \frac d2 \right) u_\mu(x)\,.
\]

The reason for introducing $V_\mu$ is the following identity for the mass derivative.
\begin{lemma}\label{Lem_mass_derivative}
	Let $d \geq 2$, $1 < q < p < \infty$, and $0 < \mu < \mu_*(p, q)$. Then,
	\begin{equation}\label{Eq_Mprime_relation_Vmu}
		\mu M'(\mu) = 2 \mu^{\kappa} \pscal{\tilde{u}_\mu}{V_\mu}\,.
	\end{equation}
	In particular,
	\[
		M'(\mu) = 0 \quad\Leftrightarrow\quad \pscal{\tilde{u}_\mu}{V_\mu} = 0\,.
	\]
\end{lemma}
\begin{proof}
	The mass derivative exists by Lewin--Rota~Nodari's resolvent formula~\cite[(3.7)]{LewRot-20}, which, together with~\eqref{Eq_linearized_operators_scaling}, gives
	\[
		\mu M'(\mu) = -2 \mu^{\kappa} \pscal{\tilde{u}_\mu}{\mathcal{R}_\mu(\tilde{u}_\mu)}\,.
	\]
	By integration by parts, $\pscal{\tilde{u}_\mu}{(x \cdot \nabla + d/2) \tilde{u}_\mu} = 0$. The representation of $V_\mu$ above therefore gives
	\[
		-\pscal{\tilde{u}_\mu}{\mathcal{R}_\mu(\tilde{u}_\mu)} = \pscal{\tilde{u}_\mu}{V_\mu}\,.
	\]
	This proves~\eqref{Eq_Mprime_relation_Vmu}, and the last assertion follows since $\mu > 0$.
\end{proof}

For the TFDW exponents, this resolvent formula already appears in~\cite[second remark following Conjecture~7]{Ricaud-18}, where strict negativity of the resolvent pairing is conjectured and subsequently assumed in the proof of~\cite[Proposition~44]{Ricaud-18} to obtain radial coercivity under the mass constraint. Theorem~\ref{Thm_strict_monotonicity} proves this conjectured sign, not only for the TFDW exponents but throughout the mass-subcritical and mass-critical regimes.

\subsection{Sign properties and radial comparison}

We first establish the sign of $\widetilde{\mathcal{L}}_\mu V_\mu$. Define $C_t := 4 - d (t - 1)$.
\begin{lemma}\label{Lem_Vmu}
	Let $d \geq 2$, $1 < q < p < \infty$, and $0 < \mu < \mu_*(p, q)$. Then
	\[
		\widetilde{\mathcal{L}}_\mu V_\mu = -\frac14 \tilde{u}_\mu^q \left(C_q - C_p \mu^\nu \tilde{u}_\mu^{p - q}\right).
	\]
	In particular, $\widetilde{\mathcal{L}}_\mu V_\mu < 0$ on $\R^d$ if and only if $q \leq 1 + 4/d$.
\end{lemma}
\begin{proof}
	From the definition, $\widetilde{\mathcal{L}}_\mu V_\mu = (\kappa/2) \widetilde{\mathcal{L}}_\mu \tilde{u}_\mu - \nu \mu^\nu \tilde{u}_\mu^p$, with $\widetilde{\mathcal{L}}_\mu \tilde{u}_\mu = -(q - 1) \tilde{u}_\mu^q + (p - 1) \mu^\nu \tilde{u}_\mu^p$, giving the formula.

	Since $\tilde{u}_\mu$ attains its maximum at the origin, $\Delta \tilde{u}_\mu(0) \leq 0$. Evaluating~\eqref{Eq_normalized_equation} at the origin and dividing by $\tilde{u}_\mu(0)^q > 0$ gives
	\[
		0 < \mu^\nu \tilde{u}_\mu(0)^{p - q} \leq 1 - \tilde{u}_\mu(0)^{1 - q} < 1\,.
	\]
	Since $\tilde{u}_\mu$ is strictly decreasing and $p > q$, the same strict bounds hold at every radius:
	\[
		0 < \mu^\nu \tilde{u}_\mu(r)^{p - q} < 1\,, \qquad \forall\, r \geq 0\,.
	\]
	Writing the bracket as
	\[
		C_q \left(1 - \mu^\nu \tilde{u}_\mu^{p - q}\right) + d (p - q) \mu^\nu \tilde{u}_\mu^{p - q}
	\]
	therefore proves strict negativity of $\widetilde{\mathcal{L}}_\mu V_\mu$ when $q \leq 1 + 4/d$. If $q > 1 + 4/d$, the bracket tends to $C_q < 0$ as $r \to +\infty$, proving the converse.
\end{proof}

Following~\cite[(7.6)--(7.7) and Lemma~7.3]{LewRot-20} (see also~\cite[(2.9)--(2.14) and Lemmas~7--8]{LewRot-15}), let $\tilde{v}$ be the regular radial solution of
\begin{equation}\label{Eq_linearized_Cauchy_problem}
	\begin{cases}
		\widetilde{\mathcal{L}}_\mu \tilde{v} = 0\,, \\
		\tilde{v}(0) = 1\,, \quad \tilde{v}'(0) = 0\,.
	\end{cases}
\end{equation}

We define the radial Wronskian of $\tilde{v}$ and a radial function $f$ by
\begin{equation}\label{Def_radial_Wronskian}
	W_f(r) := r^{d-1} (\tilde{v}(r) f'(r) - \tilde{v}'(r) f(r) ).
\end{equation}
By comparing $\tilde{v}$ with both the profile and the inhomogeneous response $V_\mu$ and proving strict positivity of the Wronskian limits and the required moment signs, we determine the nodal structure of $V_\mu$ under the mass-orthogonality condition.
\begin{lemma}\label{Lem_radial_sign_properties}
	Let $d \geq 2$, $1 < q < p < \infty$, $q \leq 1 + 4/d$, and $0 < \mu < \mu_*(p, q)$.
	Then $\tilde{v}$, defined by~\eqref{Eq_linearized_Cauchy_problem}, has exactly one positive zero $r_*$, which is simple, and
	\begin{equation}\label{Eq_bound_at_radial_zero}
		(q - 1) - (p - 1) \mu^\nu \tilde{u}_\mu(r_*)^{p - q} > 0\,.
	\end{equation}

	Let $\vartheta:[0, \tilde{u}_\mu(0)] \to [0, \infty)$ be continuous, nondecreasing, and not identically zero. Then,
	\[
		\mathcal{I}_\vartheta := \int_0^\infty \tilde{v}(r) \tilde{u}_\mu(r)^q \vartheta(\tilde{u}_\mu(r)) r^{d-1} \dd r > 0\,.
	\]
	In particular, for $\vartheta_s(y) := y^{s - q}$ with $s \geq q$, we have
	\[
		\mathcal{I}_s := \mathcal{I}_{\vartheta_s} = \int_0^\infty \tilde{v}(r) \tilde{u}_\mu(r)^s r^{d-1} \dd r > 0\,.
	\]

	Moreover, the radial Wronskians $W_{\tilde{u}_\mu}$ and $W_{V_\mu}$, defined by~\eqref{Def_radial_Wronskian}, satisfy
	\begin{align*}
		W_{\tilde{u}_\mu}(r) &> \ell := \lim_{r \to \infty} W_{\tilde{u}_\mu}(r) > 0\,, && \forall\, r \geq r_*\,, \\
		W_{V_\mu}(r) &> 0\,, && \forall\, r > 0\,, \\
		\shortintertext{and}
		\lim_{r \to \infty} W_{V_\mu}(r) &= \frac{\kappa}{2} \ell + \nu \mu^\nu \mathcal{I}_p > 0\,.
	\end{align*}

	Finally, if $\pscal{\tilde{u}_\mu}{V_\mu} = 0$, then $V_\mu$ has exactly one zero $r_\mu \in (0, r_*)$, which is simple, with
	\[
		V_\mu < 0 \text{ on } [0, r_\mu) \quad \text{and} \quad V_\mu > 0 \text{ on } (r_\mu, +\infty)\,.
	\]
\end{lemma}
\begin{proof}
	By \cite[Lemma~7.1(3)--(4)]{LewRot-20}, $\tilde{u}_\mu$ is positive and strictly decreasing, with $\tilde{u}_\mu, \tilde{u}_\mu' \to 0$ at infinity. In order to apply the conclusions of~\cite[Lemma~7.3(1)--(2)]{LewRot-20} to $\tilde{v}$, let $v$ be the regular radial solution of
	\[
		\begin{cases}
			\mathcal{L}_\mu v = 0\,, \\
			v(0) = 1, \quad v'(0) = 0\,.
		\end{cases}
	\]
	This is precisely the function $v_y$ defined in~\cite[(7.6)]{LewRot-20} for $y = u_\mu(0)$. The scaling identity~\eqref{Eq_linearized_operators_scaling} and uniqueness of regular radial solutions give $\tilde{v}(r) = v(r/\sqrt{\mu})$, where $\tilde{v}$ is defined by~\eqref{Eq_linearized_Cauchy_problem}. Thus, $\tilde{v}$ has exactly one simple zero $r_*$, with $\tilde{v} > 0$ before $r_*$ and $\tilde{v}(r), \tilde{v}'(r) < 0$ for all sufficiently large~$r$.

	The same reference gives $\tilde{u}_\mu, \tilde{u}_\mu' = O(e^{-r} r^{-(d - 1)/2})$.

	By~\eqref{Eq_linearized_Cauchy_problem}, we have
	\[
		\frac{\dd}{\dd r} \begin{pmatrix} \tilde{v}\\\tilde{v}' \end{pmatrix} = \mathcal{A} \begin{pmatrix} \tilde{v}\\\tilde{v}' \end{pmatrix}, \qquad \text{where } \mathcal{A}(r) := \begin{pmatrix} 0 & 1\\-\tilde{g}_\mu'(\tilde{u}_\mu(r)) & -(d - 1)/r \end{pmatrix}.
	\]
	Since $\tilde{u}_\mu(r) \to 0$ and $\tilde{g}_\mu'(0) = -1$, we have
	\[
		\mathcal{A}(r) \xrightarrow[r \to +\infty]{} \mathcal{A}_\infty := \begin{pmatrix} 0 & 1\\1 & 0 \end{pmatrix}.
	\]
	The limiting matrix $\mathcal{A}_\infty$ has Euclidean operator norm $1$: $\normt{\mathcal{A}_\infty} = 1$. Hence, for every $\varepsilon > 0$, there exists $R_\varepsilon \geq 1$ such that $\normt{\mathcal{A}(r)} \leq 1 + \varepsilon$ for all $r \geq R_\varepsilon$. By Gronwall's inequality,
	\[
		\norm{(\tilde{v}(r), \tilde{v}'(r))}_2 \leq \norm{(\tilde{v}(R_\varepsilon), \tilde{v}'(R_\varepsilon))}_2 e^{(1 + \varepsilon) (r - R_\varepsilon)}\,, \qquad \forall\,r \geq R_\varepsilon\,.
	\]
	Consequently, by continuity on $[1, R_\varepsilon]$, there exists $C_\varepsilon > 0$ such that
	\[
		|\tilde{v}(r)| + |\tilde{v}'(r)| \leq C_\varepsilon e^{(1 + \varepsilon) r}\,, \qquad \forall\,r \geq 1\,.
	\]
	For any $s > 1$, choosing $0 < \varepsilon < s - 1$ proves the absolute convergence of $\mathcal{I}_s$.

	By~\eqref{Eq_linearized_Cauchy_problem} and~\eqref{Def_radial_Wronskian}, for a regular radial function $f$, we have
	\[
		W_f'(r) = -\tilde{v}(r) \widetilde{\mathcal{L}}_\mu f(r) r^{d-1} \quad \text{and} \quad W_f(0) = 0\,.
	\]
	To determine the signs of the moments, we use the following identities, derived from the normalized equation and the Wronskian identity:
	\begin{align*}
		\widetilde{\mathcal{L}}_\mu \tilde{u}_\mu &= \left(-(q - 1) + (p - 1) \mu^\nu \tilde{u}_\mu^{p - q} \right) \tilde{u}_\mu^q\\
		\shortintertext{and}
		W_{\tilde{u}_\mu}'(r) &= r^{d-1} \tilde{v}(r) \left( (q - 1) - (p - 1) \mu^\nu \tilde{u}_\mu(r)^{p - q} \vphantom{\tilde{u}_\mu^{p - q}} \right) \tilde{u}_\mu(r)^q\,.
	\end{align*}
	Since $W_{\tilde{u}_\mu}(r_*) = -r_*^{d-1} \tilde{v}'(r_*) \tilde{u}_\mu(r_*) > 0$, we must have~\eqref{Eq_bound_at_radial_zero}. Indeed, otherwise the strict decrease of $\tilde{u}_\mu$ would imply $(q - 1) - (p - 1) \mu^\nu \tilde{u}_\mu(r)^{p - q} < 0$ for $0 < r < r_*$ and, since $\tilde{v} > 0$ on that interval, this would give $W_{\tilde{u}_\mu}' < 0$, contradicting $W_{\tilde{u}_\mu}(0) = 0 < W_{\tilde{u}_\mu}(r_*)$.

	The absolute convergence of $\mathcal{I}_q$ and $\mathcal{I}_p$ just established implies that $W_{\tilde{u}_\mu}' \in L^1((0, +\infty))$, so the limit $\ell$ in the statement exists. In order to prove $\ell > 0$, we now work on a tail $(R, +\infty)$ where, by the above properties, $\tilde{v}, \tilde{v}' < 0$, $\tilde{u}_\mu > 0$, and $\tilde{u}_\mu' < 0$. For any differentiable function $f$, define its logarithmic derivative by
	\[
		\gamma_f := \frac{f'}{f} \quad \text{wherever } f \neq 0\,.
	\]

	We have $\gamma_{\tilde{u}_\mu} < 0$ and $\gamma_{\tilde{v}} > 0$ on this tail. The radial equation gives
	\begin{equation}\label{Eq_profile_logarithmic_derivative}
		\gamma_{\tilde{u}_\mu}' = -\gamma_{\tilde{u}_\mu}^2 - \frac{d - 1}{r} \gamma_{\tilde{u}_\mu} - \frac{\tilde{g}_\mu(\tilde{u}_\mu)}{\tilde{u}_\mu}\,.
	\end{equation}
	Since $\tilde{u}_\mu \to 0$, we have $-\tilde{g}_\mu(\tilde{u}_\mu)/\tilde{u}_\mu \to 1$. Increasing $R$ if necessary, we may assume that $-\tilde{g}_\mu(\tilde{u}_\mu)/\tilde{u}_\mu \geq 1/2$ and $\tilde{u}_\mu(r) < 1$ for $r \geq R$. If $-1/2 \leq \gamma_{\tilde{u}_\mu}(r_0) < 0$ at a radius $r_0 \geq R$, \eqref{Eq_profile_logarithmic_derivative} gives $\gamma_{\tilde{u}_\mu}' \geq 1/4$ as long as $-1/2 \leq \gamma_{\tilde{u}_\mu} < 0$, forcing $\gamma_{\tilde{u}_\mu}$, and consequently $\tilde{u}_\mu'$, to vanish at a finite radius, contradicting $\tilde{u}_\mu' < 0$. Hence $\gamma_{\tilde{u}_\mu} < -1/2$ for $r \geq R$. The Wronskian identity then yields
	\[
		W_{\tilde{u}_\mu}(r) = r^{d-1} (-\tilde{v}(r)) \tilde{u}_\mu(r) (\gamma_{\tilde{v}}(r) - \gamma_{\tilde{u}_\mu}(r)) > 0
	\]
	and
	\[
		\frac{W_{\tilde{u}_\mu}'(r)}{W_{\tilde{u}_\mu}(r)} = -\frac{(q - 1) - (p - 1) \mu^\nu \tilde{u}_\mu(r)^{p - q}}{\gamma_{\tilde{v}}(r) - \gamma_{\tilde{u}_\mu}(r)} \tilde{u}_\mu(r)^{q - 1}\,.
	\]
	This logarithmic derivative is integrable on $(R, +\infty)$ because $\gamma_{\tilde{v}} - \gamma_{\tilde{u}_\mu} > 1/2$ and the numerator of the right-hand side is bounded, while $\tilde{u}_\mu^{q - 1}$ decays exponentially. Hence $\log W_{\tilde{u}_\mu}(r)$ converges to a finite limit, and therefore $\ell > 0$.

	The single sign change of $\tilde{v}$ at $r_*$ and the strict decrease of $\tilde{u}_\mu$ give
	\[
		\tilde{v}(r) \left(\tilde{u}_\mu(r)^{p - q} - \tilde{u}_\mu(r_*)^{p - q}\right) > 0\,, \qquad \forall\,r \in (0, +\infty) \setminus \{ r_* \}\,.
	\]
	Integrating the identity for $W_{\tilde{u}_\mu}'$ from zero to infinity, using $W_{\tilde{u}_\mu}(0) = 0$, and invoking the absolute integrability established above, we obtain
	\[
		\ell = \int_0^\infty \tilde{v}(r) \left( (q - 1) - (p - 1) \mu^\nu \tilde{u}_\mu(r)^{p - q} \vphantom{\tilde{u}_\mu^{p - q}} \right) \tilde{u}_\mu(r)^q r^{d-1} \dd r\,.
	\]
	Together with the sign comparison above, this implies
	\[
		0 < \ell < \left( (q - 1) - (p - 1) \mu^\nu \tilde{u}_\mu(r_*)^{p - q} \vphantom{\tilde{u}_\mu^{p - q}} \right) \mathcal{I}_q\,.
	\]
	Since the coefficient on the right is strictly positive by~\eqref{Eq_bound_at_radial_zero}, we conclude that $\mathcal{I}_q > 0$.

	For $\vartheta$ as in the statement, adding and subtracting $\vartheta(\tilde{u}_\mu(r_*)) \mathcal{I}_q$ yields
	\[
		\mathcal{I}_\vartheta = \vartheta(\tilde{u}_\mu(r_*)) \mathcal{I}_q + \int_0^\infty \tilde{v}(r) \left[ \vartheta(\tilde{u}_\mu(r)) - \vartheta(\tilde{u}_\mu(r_*)) \right] \tilde{u}_\mu(r)^q r^{d-1} \dd r\,.
	\]
	Since $\mathcal{I}_q > 0$ and $\vartheta \geq 0$, the first term on the right is nonnegative. The same sign argument as above shows that the second is also nonnegative. In fact, $\mathcal{I}_\vartheta > 0$. Indeed, either $\vartheta(\tilde{u}_\mu(r_*)) > 0$ and the first term is strictly positive, or $\vartheta(\tilde{u}_\mu(r_*)) = 0$ and continuity, monotonicity, and $\vartheta\not\equiv 0$ imply $\vartheta(y) > 0$ for some $y \in (\tilde{u}_\mu(r_*), \tilde{u}_\mu(0))$, so the integrand in the second term is strictly positive on a subinterval of $(0, r_*)$. Therefore, specializing to $\vartheta = \vartheta_s$ gives $\mathcal{I}_s = \mathcal{I}_{\vartheta_s} > 0$ for every $s \geq q$.

	Since $\widetilde{\mathcal{L}}_\mu \mathcal{R}_\mu(\tilde{u}_\mu^p) = \tilde{u}_\mu^p$, the Wronskian identity gives $\lim_{r \to \infty} W_{\mathcal{R}_\mu(\tilde{u}_\mu^p)}(r) = -\mathcal{I}_p$. Together with~\eqref{Def_Vmu} and $\kappa \geq 0$, it yields
	\[
		\lim_{r \to \infty} W_{V_\mu}(r) = \frac{\kappa}2 \ell + \nu \mu^\nu \mathcal{I}_p > 0\,.
	\]
	By Lemma~\ref{Lem_Vmu} and the unique sign change of $\tilde{v}$ at $r_*$, $W_{V_\mu}'(r) = -r^{d-1} \tilde{v}(r) \widetilde{\mathcal{L}}_\mu V_\mu$ is strictly positive on $(0, r_*)$ and strictly negative on $(r_*, \infty)$. Together with $W_{V_\mu}(0) = 0$ and its strictly positive limit, this proves $W_{V_\mu}(r) > 0$ for every $r > 0$.

	For $r \in (0, r_*) \cup (r_*, +\infty)$,
	\[
		\left(\frac{V_\mu}{\tilde{v}}\right)' (r) = \frac{W_{V_\mu}(r)}{r^{d-1} \tilde{v}(r)^2} > 0\,.
	\]
	Since $V_\mu(r) \to 0$ by~\eqref{Def_Vmu} and $\tilde{v}(r) \to -\infty$ by \cite[Lemma~7.3(2)]{LewRot-20}, $V_\mu/\tilde{v} \to 0$ at infinity. Thus, $V_\mu/\tilde{v} < 0$ on $(r_*, \infty)$, and $V_\mu > 0$ there. Moreover, $W_{V_\mu}(r_*) = -r_*^{d-1} \tilde{v}'(r_*) V_\mu(r_*) > 0$ gives $V_\mu(r_*) > 0$.

	If $\pscal{\tilde{u}_\mu}{V_\mu} = 0$, positivity of $\tilde{u}_\mu$ on $[0, +\infty)$ and of $V_\mu$ on $[r_*, +\infty)$ requires $V_\mu < 0$ somewhere in $(0, r_*)$. The strict increase of $V_\mu/\tilde{v}$ on $(0, r_*)$, together with $\tilde{v} > 0$ there and $V_\mu(r_*) > 0$, gives exactly one zero $r_\mu \in (0, r_*)$ and the stated signs. Finally, this zero is simple because $W_{V_\mu}(r_\mu) = r_\mu^{d-1} \tilde{v}(r_\mu) V_\mu'(r_\mu) > 0$.
\end{proof}

\section{Strict mass monotonicity for larger \texorpdfstring{$p$}{p}}
We first apply the preliminary results to the larger-$p$ region. Recall that~\eqref{Eq_parameter_region_sigma} defines
\[
	\sigma = d p + (d - 2) q - 2 (d + 1)\,.
\]
\begin{proposition}\label{Prop_region1}
	Let $d \geq 2$ and $1 < q < p < \infty$, with $q \leq 1 + 4/d$. Then,
	\[
		\sigma \geq 0 \qquad \Rightarrow \qquad \forall\, \mu \in (0, \mu_*(p, q))\,, \ M'(\mu) > 0\,.
	\]
\end{proposition}
\begin{proof}
	We argue by contradiction and suppose that $M'(\mu) = 0$ for some $0 < \mu < \mu_*(p, q)$. Equivalently, by Lemma~\ref{Lem_mass_derivative}, $\tilde{u}_\mu$ and $V_\mu$ are orthogonal in $L^2(\R^d)$. Fix this value of $\mu$ in what follows.

	Lemma~\ref{Lem_Vmu} gives $\widetilde{\mathcal{L}}_\mu V_\mu < 0$ and, by orthogonality, Lemma~\ref{Lem_radial_sign_properties} gives a unique simple zero $r_\mu > 0$ of $V_\mu$, with $V_\mu < 0$ on $[0, r_\mu)$ and $V_\mu > 0$ on $(r_\mu, +\infty)$.

	As in the linearized tests of~\cite[Section~4.4]{LewRot-20}, we combine the profile with a dilation. For a real parameter $s$, set
	\[
		f := \tilde{u}_\mu + s\,x \cdot \nabla \tilde{u}_\mu\,.
	\]
	The normalized equation and the linearized dilation identity~\eqref{Eq_linearized_dilation_identity} give
	\[
		\widetilde{\mathcal{L}}_\mu f = -2 s \tilde{u}_\mu + (2 s - q + 1) \tilde{u}_\mu^q - (2 s - p + 1) \mu^\nu \tilde{u}_\mu^p\,.
	\]
	To exploit the orthogonality and nodal structure of $V_\mu$, we seek a strictly increasing weight in the nonlinear factor obtained after factoring out $\tilde{u}_\mu$ from the last two terms. In view of the bound $0 < \mu^\nu \tilde{u}_\mu^{p - q} < 1$ established in the proof of Lemma~\ref{Lem_Vmu}, we choose $s$ so that the derivative of this weight is a positive multiple of $y^{q - 2} (1 - \mu^\nu y^{p - q})$. This leads to the condition $(q - 1) (2 s - q + 1) = (p - 1) (2 s - p + 1)$, which gives $s = (p + q - 2)/2$. With this choice, define
	\[
		\Phi(y) := \frac{p - 1}{q - 1} y^{q - 1} - \mu^\nu y^{p - 1}, \qquad \forall\,y \in [0, \tilde{u}_\mu(0)]\,.
	\]
	By the definitions of $\nu$ and $\tilde{g}_\mu$, this weight can also be written as
	\[
		\Phi(y) = 1 + \frac{\tilde{g}_\mu(y)}{y} + \nu y^{q - 1}\,, \qquad \forall\,y \in (0, \tilde{u}_\mu(0)]\,.
	\]
	The contradiction will follow from two incompatible sign estimates on
	\[
		X := \pscal{\tilde{u}_\mu (\Phi \circ \tilde{u}_\mu)}{V_\mu}.
	\]
	We have
	\[
		\widetilde{\mathcal{L}}_\mu f = -2 s \tilde{u}_\mu + (q - 1) \tilde{u}_\mu \Phi(\tilde{u}_\mu) \quad \text{and} \quad \widetilde{\mathcal{L}}_\mu V_\mu = -\frac14 (C_q \tilde{u}_\mu^q - C_p \mu^\nu \tilde{u}_\mu^p),
	\]
	where the second identity follows from Lemma~\ref{Lem_Vmu}. Here $C_q \geq 0$ since $q \leq 1 + 4/d$.

	The $H^2$-regularity established in Section~\ref{Sec_preliminaries} justifies the following self-adjoint pairing, using the orthogonality $\pscal{\tilde{u}_\mu}{V_\mu} = 0$:
	\[
		\pscal{\widetilde{\mathcal{L}}_\mu V_\mu}{f} = \pscal{V_\mu}{\widetilde{\mathcal{L}}_\mu f} = (q - 1) X\,.
	\]
	The integration-by-parts identity
	\[
		\int_{\R^d} (x \cdot \nabla \tilde{u}_\mu(x)) \tilde{u}_\mu(x)^t \dd x = -d \frac{N_{t + 1}}{t + 1}, \qquad \forall\,t > 0\,,
	\]
	then gives
	\[
		4 (q - 1) X = C_q \left(\frac{d s}{q + 1} - 1\right) N_{q + 1} - C_p \left(\frac{d s}{p + 1} - 1\right) \mu^\nu N_{p + 1}\,.
	\]
	Setting
	\begin{align*}
		b_0 &:= C_q \left(\frac{d s}{q + 1} - 1\right) = \frac{C_q \sigma}{2 (q + 1)}\\
		\shortintertext{and}
		b_1 &:= b_0 - C_p \left(\frac{d s}{p + 1} - 1\right) = \frac{p - q}{(p + 1) (q + 1)} \left[(d - q + 1) \sigma + (d - 2) (q - 1) (q + 1)\right],
	\end{align*}
	we have $b_0, b_1 \geq 0$, since $\sigma \geq 0$, $C_q \geq 0$, and $d - q + 1 \geq 0$ for $d \geq 2$ and $q \leq 1 + 4/d$. Testing~\eqref{Eq_normalized_equation} against $\tilde{u}_\mu$ gives (cf.~\cite[(3.3)--(3.4) and Section~5.1]{MorMur-14} and~\cite[(4.11)--(4.12)]{LewRot-20})
	\begin{equation}\label{Eq_normalized_Nehari}
		N_{q + 1} - \mu^\nu N_{p + 1} = \int_{\R^d} \left(|\nabla \tilde{u}_\mu|^2 + |\tilde{u}_\mu|^2\right) > 0\,.
	\end{equation}
	Consequently, $X \geq 0$ since the self-adjoint pairing above becomes
	\[
		4 (q - 1) X = b_0 \left(N_{q + 1} - \mu^\nu N_{p + 1}\right) + b_1 \mu^\nu N_{p + 1} \geq 0\,.
	\]

	To prove that $X < 0$, observe that the pointwise bound established in the proof of Lemma~\ref{Lem_Vmu} gives
	\[
		\Phi'(y) = \frac{p - 1}{y} \left(1 + \frac{\tilde{g}_\mu(y)}{y}\right) = (p - 1) y^{q - 2} \left(1 - \mu^\nu y^{p - q}\right) > 0\,, \qquad \forall\,y \in (0, \tilde{u}_\mu(0)]\,.
	\]
	Since $\tilde{u}_\mu(r)$ is strictly decreasing, $\Phi(\tilde{u}_\mu(r))$ is strictly decreasing as well. Hence, $V_\mu(r)$ and $\Phi(\tilde{u}_\mu(r)) - \Phi(\tilde{u}_\mu(r_\mu))$ have opposite signs for every~$r \neq r_\mu$. Using the orthogonality $\pscal{\tilde{u}_\mu}{V_\mu} = 0$ to subtract the constant value $\Phi(\tilde{u}_\mu(r_\mu))$ from the weight gives
	\begin{align*}
		X = \int_{\R^d} \tilde{u}_\mu V_\mu (\Phi \circ \tilde{u}_\mu) &= \int_{\R^d} \tilde{u}_\mu(x) V_\mu(x) [ \Phi(\tilde{u}_\mu(x)) - \Phi(\tilde{u}_\mu(r_\mu)) ] \dd x\\
		&= |\mathbb{S}^{d-1}| \int_0^\infty \tilde{u}_\mu(r) V_\mu(r) [ \Phi(\tilde{u}_\mu(r)) - \Phi(\tilde{u}_\mu(r_\mu)) ] r^{d-1} \dd r < 0\,,
	\end{align*}
	contradicting $X \geq 0$.

	Therefore $M'(\mu)$ never vanishes on $(0, \mu_*(p, q))$. By~\eqref{Eq_no_zero_equivalence}, this proves Proposition~\ref{Prop_region1}.
\end{proof}

\section{Strict mass monotonicity for smaller \texorpdfstring{$p$}{p}}
We now turn to the complementary smaller-$p$ region.
\begin{proposition}\label{Prop_region2}
	Let $d \geq 2$ and $1 < q < p < \infty$. Then,
	\[
		\sigma < 0 \qquad \Rightarrow \qquad \forall\, \mu \in (0, \mu_*(p, q))\,, \ M'(\mu) > 0\,.
	\]
\end{proposition}
We first establish several auxiliary results, which we then combine to prove Proposition~\ref{Prop_region2} at the end of this section.

\medskip

Using
\[
	\sigma = d(p-1) + (d - 2) (q - 1) - 4 = 2 (d - 1) (q - 1) + d(p-q) - 4\,,
\]
together with $p > q > 1$ and $d \geq 2$, we see that the condition $\sigma < 0$ implies
\[
	1 < q < p < 1 + \frac{4}{d} \quad \text{and} \quad q < 1 + \frac{2}{d - 1} \leq 1 + \frac{4}{d}.
\]
In particular, the exponent restriction of Theorem~\ref{Thm_strict_monotonicity} is automatically satisfied in this region.

We retain the normalized profile $\tilde{u}_\mu$, its radial linearization $\widetilde{\mathcal{L}}_\mu$, and $V_\mu$ from Section~\ref{Sec_preliminaries}. Since $q \leq 1 + 4/d$, the identity~\eqref{Eq_Mprime_relation_Vmu} and the conclusions of Lemmas~\ref{Lem_Vmu} and~\ref{Lem_radial_sign_properties} apply in the present region.

We first establish a lower bound on the profile at the origin. This bound will be used both to prove the monotonicity of $V_\mu/\tilde{u}_\mu$ beyond its zero and to establish the positivity of the radial Pohozaev quantity introduced below. These properties will then be combined to obtain the desired contradiction.

For any $\mu > 0$ such that $M'(\mu) = 0$, let $r_\mu$ denote the unique zero of $V_\mu$, across which it changes sign from negative to positive, as given by Lemma~\ref{Lem_radial_sign_properties}.
\begin{lemma}\label{Lem_region2_bound_rescaled_profile_at_origin}
	Suppose $M'(\mu) = 0$ for some $\mu > 0$, under the exponent assumptions of Proposition~\ref{Prop_region2}. Then
	\[
		1 > \mu^\nu \tilde{u}_\mu(0)^{p - q} > \frac{(p + 1) (q - 1)}{(q + 1) (p - 1)} > \frac{q - 1}{p - 1} > 0\,.
	\]
	In particular, the function $k(r) := (q - 1) - (p - 1) \mu^\nu \tilde{u}_\mu(r)^{p - q}$ therefore increases strictly from a negative value to $q - 1 > 0$.
\end{lemma}
For the following proof and subsequent arguments, we define
\[
	D_t := 2 (t + 1) - d (t - 1) = C_t + 2 (t - 1) \quad \text{and} \quad A := 2 (q + 1) - d (p - 1)\,.
\]
Since $\sigma < 0$, we have $A = d (q - 1) - \sigma > 0$. Moreover, recalling that $C_t := 4 - d (t - 1)$, we can write
\[
    C_p = (d - 2) (q - 1) - \sigma > 0\,.
\]
The exponent bounds $1 < q < p < 1 + 4/d$ then imply $C_q > C_p > 0$ and $D_q, D_p > 0$.
\begin{proof}
	We again use a dilation test, now choosing the rescaling that preserves the $L^{q + 1}$-norm so that the pairing with $\tilde{u}_\mu^q$ vanishes and only the defocusing power contributes to the pairing with the linearized source of $V_\mu$. Consider its infinitesimal generator
	\[
		\Lambda_{q + 1} \tilde{u}_\mu(r) := r \tilde{u}_\mu'(r) + \frac{d}{q + 1} \tilde{u}_\mu(r)\,.
	\]
	Integration by parts gives
	\[
		\pscal{\tilde{u}_\mu^q}{\Lambda_{q + 1} \tilde{u}_\mu} = 0 \quad \text{and} \quad \pscal{\tilde{u}_\mu^p}{\Lambda_{q + 1} \tilde{u}_\mu} = \frac{d (p - q)}{(p + 1) (q + 1)} N_{p + 1} > 0\,.
	\]
	The normalized equation~\eqref{Eq_normalized_equation}, the linearized dilation identity~\eqref{Eq_linearized_dilation_identity}, and Lemma~\ref{Lem_Vmu} yield
	\[
		\widetilde{\mathcal{L}}_\mu(\Lambda_{q + 1} \tilde{u}_\mu) = -2 \tilde{u}_\mu + \frac{D_q}{q + 1} \tilde{u}_\mu^q - \frac{A}{q + 1} \mu^\nu \tilde{u}_\mu^p \quad \text{and} \quad \widetilde{\mathcal{L}}_\mu V_\mu = -\frac14 \left(C_q \tilde{u}_\mu^q - C_p \mu^\nu \tilde{u}_\mu^p\right).
	\]
	Both test functions belong to $H^2_{\mathrm{rad}}(\R^d)$ by Lemma~\ref{Lem_regularity}. Testing the first identity against $V_\mu$ and the second against $\Lambda_{q + 1} \tilde{u}_\mu$, and using $\pscal{\tilde{u}_\mu}{V_\mu} = 0$, gives
	\begin{equation}\label{Eq_region2_pairing}
		4 (p + 1) \left[D_q \pscal{\tilde{u}_\mu^q}{V_\mu} - A \mu^\nu \pscal{\tilde{u}_\mu^p}{V_\mu}\right] = d (p - q) C_p \mu^\nu N_{p + 1} > 0\,.
	\end{equation}

	If $(p - 1) A \mu^\nu \tilde{u}_\mu(0)^{p - q} \leq (q - 1) D_q$, the function $y \mapsto D_q y^{q - 1} - A \mu^\nu y^{p - 1}$ is strictly increasing on $(0, \tilde{u}_\mu(0))$, since its derivative equals $y^{q - 2} [(q - 1) D_q - (p - 1) A \mu^\nu y^{p - q}] > 0$ there. Subtracting its value at $\tilde{u}_\mu(r_\mu)$ inside the integral on the left-hand side of~\eqref{Eq_region2_pairing}, by $\pscal{\tilde{u}_\mu}{V_\mu} = 0$, then makes the integral strictly negative by the nodal signs of $V_\mu$. This is impossible, so
	\[
		\mu^\nu \tilde{u}_\mu(0)^{p - q} > \frac{(q - 1) D_q}{(p - 1) A}\,.
	\]

	The identity
	\[
		(q + 1) D_q - (p + 1) A = (p - q) (\sigma + 2 d) > 0
	\]
	holds with strict positivity since $\sigma > -4$ and $d \geq 2$. Hence,
	\[
		\frac{(q - 1) D_q}{(p - 1) A} > \frac{(p + 1) (q - 1)}{(q + 1) (p - 1)} > \frac{q - 1}{p - 1}.
	\]
	The maximum argument in the proof of Lemma~\ref{Lem_Vmu} gives $\mu^\nu \tilde{u}_\mu(0)^{p - q} < 1$. Finally, $\tilde{u}_\mu$ is strictly decreasing and tends to zero, so $k$ is strictly increasing from a negative value to $q - 1$.
\end{proof}

\medskip

The next comparison uses the positive moments $\mathcal{I}_q$ and $\mathcal{I}_p$, the weighted Wronskians, and the strict limit $\ell > 0$ from Lemma~\ref{Lem_radial_sign_properties}.
\begin{lemma}\label{Lem_region2_quotient_monotonicity}
	Suppose $M'(\mu) = 0$ with $\mu > 0$. Then
	\[
		\left(\frac{V_\mu}{\tilde{u}_\mu}\right)' > 0 \qquad \text{on } (r_\mu, +\infty)\,.
	\]
\end{lemma}
\begin{proof}
	To study the critical points of $V_\mu/\tilde{u}_\mu$, we compare this quotient with the corresponding quotient involving the homogeneous solution $\tilde{v}$. Define
	\[
		\tau_\mu := V_\mu/\tilde{u}_\mu\,, \quad Y := \tilde{v}/\tilde{u}_\mu\,, \quad \text{and} \quad w(r) := r^{d-1} \tilde{u}_\mu(r)^2\,.
	\]
	Recall from Lemma~\ref{Lem_region2_bound_rescaled_profile_at_origin} that
	\[
		k(r) = (q - 1) - (p - 1) \mu^\nu \tilde{u}_\mu(r)^{p - q}.
	\]
	The profile and linearized equations yield the following two identities:
	\begin{equation}\label{Eq_region2_quotient_identities}
		(w \tau_\mu')' = w \tilde{u}_\mu^{q - 1} \left(\frac{C_q - C_p \mu^\nu \tilde{u}_\mu^{p - q}}4 - k \tau_\mu\right) \quad \text{and} \quad (w Y')' = -w \tilde{u}_\mu^{q - 1} k Y\,.
	\end{equation}
	By Lemma~\ref{Lem_region2_bound_rescaled_profile_at_origin}, $k$ has a unique zero $r_k$. By~\eqref{Eq_bound_at_radial_zero}, $k(r_*) > 0$, hence $r_k < r_*$. The definitions of $w$, $Y$, and $W_{\tilde{u}_\mu}$ give $w Y' = -W_{\tilde{u}_\mu}$. Radial regularity implies $\lim_{r \downarrow 0} w(r) Y'(r) = 0$, while Lemma~\ref{Lem_radial_sign_properties} gives $w(r_*) Y'(r_*) = -W_{\tilde{u}_\mu}(r_*) < 0$. The second identity in~\eqref{Eq_region2_quotient_identities} shows that $w Y'$ increases strictly on $(0, r_k)$ and decreases strictly on $(r_k, r_*)$, so $Y'$ changes sign exactly once on $(0, r_*)$, from positive to negative, at some $r_Y \in (r_k, r_*)$. For $r \geq r_*$, Lemma~\ref{Lem_radial_sign_properties} gives $W_{\tilde{u}_\mu}(r) > \ell > 0$, hence $Y'(r) < 0$ on $(r_*, \infty)$.

	To determine the nature of a critical point $R$ of $\tau_\mu$, we combine the identities, using coefficients evaluated at $R$, so that the resulting source vanishes at $r = R$ (cf.~\cite[Lemma~8]{LewRot-15} and~\cite[Lemma~7.3]{LewRot-20}). The remaining term can then be controlled using the positivity of the moments established in Lemma~\ref{Lem_radial_sign_properties}.
	For every $R > 0$, define $\vartheta_R(y) := (y^{p - q} - \tilde{u}_\mu(R)^{p - q})_+$ for $0 \leq y \leq \tilde{u}_\mu(0)$. This weight is continuous, nonnegative, nondecreasing, and not identically zero. Since $\tilde{u}_\mu$ decreases strictly, its moment is
	\[
		\mathcal{I}_{\vartheta_R} = \int_0^R \tilde{v}(r) \tilde{u}_\mu(r)^q \left(\tilde{u}_\mu(r)^{p - q} - \tilde{u}_\mu(R)^{p - q}\right) r^{d-1} \dd r > 0
	\]
	by Lemma~\ref{Lem_radial_sign_properties}. The two identities~\eqref{Eq_region2_quotient_identities} give
	\[
		\left[w(Y \tau_\mu' - \tau_\mu Y')\right]' = w \tilde{u}_\mu^{q - 1} \frac{C_q - C_p \mu^\nu \tilde{u}_\mu^{p - q}}{4} Y\,.
	\]
	Multiplying this identity by $k(R)$ and the second identity in~\eqref{Eq_region2_quotient_identities} by $(C_q - C_p \mu^\nu \tilde{u}_\mu(R)^{p - q})/4$, adding, and integrating from $0$ to $R$, we obtain, using $(p - 1) C_q - (q - 1) C_p = 4 (p - q)$,
	\[
		w(R) \left[ k(R) Y(R) \tau_\mu'(R) + Y'(R) \left( \frac{C_q - C_p \mu^\nu \tilde{u}_\mu(R)^{p - q}}{4} - k(R) \tau_\mu(R) \right) \right] = (p - q) \mu^\nu \mathcal{I}_{\vartheta_R} > 0\,.
	\]

	Whenever $\tau_\mu'(R) = 0$, we have $Y'(R) \tau_\mu''(R) > 0$, since the first identity in~\eqref{Eq_region2_quotient_identities} and the preceding identity give
	\[
		\frac{w(R)}{\tilde{u}_\mu(R)^{q - 1}} Y'(R) \tau_\mu''(R) = (p - q) \mu^\nu \mathcal{I}_{\vartheta_R} > 0.
	\]
	Thus $\tau_\mu$ has at most one critical point before $r_Y$, necessarily a strict local minimum, and at most one after $r_Y$, necessarily a strict local maximum. There is no critical point at $r_Y$.

	We now determine the sign of $\tau_\mu'$ on the tail. By Lemma~\ref{Lem_radial_sign_properties}, both Wronskians have strictly positive finite limits. Moreover, $\tilde{u}_\mu(r)/\tilde{v}(r) \to 0$ and $V_\mu(r)/\tilde{v}(r) \to 0$. Since
	\[
		\left(\frac{\tilde{u}_\mu}{\tilde{v}}\right)' (r) = \frac{W_{\tilde{u}_\mu}(r)}{r^{d-1} \tilde{v}(r)^2} > 0\,,\qquad \forall\,r > r_*, 
	\]
	l'H\^opital's rule yields the finite limit
	\[
		\lim_{r \to \infty} \tau_\mu(r) = \lim_{r \to \infty} \frac{(V_\mu/\tilde{v})' (r)}{(\tilde{u}_\mu/\tilde{v})' (r)} = \frac{\kappa}2 + \frac{\nu \mu^\nu \mathcal{I}_p}{\ell} > \frac{\kappa}2.
	\]
	Using $C_q/4 = (q - 1) \kappa/2$, the coefficient in the first identity in~\eqref{Eq_region2_quotient_identities} satisfies
	\[
		\frac{C_q - C_p \mu^\nu \tilde{u}_\mu(r)^{p - q}}{4} - k(r) \tau_\mu(r) \xrightarrow[r \to \infty]{} -\frac{(q - 1) \nu \mu^\nu \mathcal{I}_p}{\ell} < 0\,.
	\]
	Thus $(w \tau_\mu')' < 0$ on a sufficiently large tail. If $w \tau_\mu'$ were nonpositive at some point of that tail, its strict decrease would give $w(r) \tau_\mu'(r) \leq -c < 0$ for all sufficiently large~$r$. Because $w(r) > 0$ and $w(r) \to 0$, we have $\int_R^\infty w(r)^{-1} \dd r = +\infty$, forcing $\tau_\mu(r) \to -\infty$, contrary to its finite limit. Therefore $w \tau_\mu' > 0$, and hence $\tau_\mu' > 0$, on the tail.

	By Lemma~\ref{Lem_radial_sign_properties}, $\tau_\mu'(r_\mu) = V_\mu'(r_\mu)/\tilde{u}_\mu(r_\mu) > 0$. Since $\tau_\mu' > 0$ also on a sufficiently large tail, any interval where $\tau_\mu' < 0$ between $r_\mu$ and that tail would require a local maximum of $\tau_\mu$ followed by a local minimum, contrary to the ordering of its critical points established above. Hence $\left(\frac{V_\mu}{\tilde{u}_\mu}\right)' = \tau_\mu' > 0$ throughout $(r_\mu, \infty)$.
\end{proof}

\medskip

To obtain the final contradiction, we introduce a radial Pohozaev quantity $\mathcal{P}$ and show that it is positive, increasing strictly up to a unique maximum at some radius $r_P$, and decreasing strictly thereafter. We then establish a weighted integral inequality involving $\mathcal{P}$ and $\left(V_\mu/\tilde{u}_\mu\right)'$, which will be combined with an integration-by-parts identity in the proof of Proposition~\ref{Prop_region2}.
\begin{lemma}\label{Lem_region2_Pohozaev_quantity}
	Suppose $M'(\mu) = 0$ for some $\mu > 0$, and define
	\[
		\xi(r) := \frac{D_q}{2 (q + 1)} \tilde{u}_\mu(r)^{q - 1} - \frac{D_p}{2 (p + 1)} \mu^\nu \tilde{u}_\mu(r)^{p - 1} - 1 \quad \text{and} \quad \mathcal{P}(r) := \int_0^r \tilde{u}_\mu(\rho)^2 \xi(\rho) \rho^{d-1} \,\dd \rho\,.
	\]
	Then, the function $\xi$ has exactly one zero $r_P > 0$, with $\xi > 0$ on $(0, r_P)$, and is negative and strictly decreasing on $(r_P, \infty)$. Consequently, $\mathcal{P}$ increases strictly on $(0, r_P)$ and decreases strictly on $(r_P, \infty)$, with $\mathcal{P}(r) > 0$ for every $r > 0$.
\end{lemma}
\begin{proof}
	The maximum argument in the proof of Lemma~\ref{Lem_Vmu} gives $\tilde{u}_\mu(0)^{q - 1} (1 - \mu^\nu \tilde{u}_\mu(0)^{p - q}) \geq 1$. By Lemma~\ref{Lem_region2_bound_rescaled_profile_at_origin}, $\mu^\nu \tilde{u}_\mu(0)^{p - q} > (p + 1) (q - 1)/((q + 1) (p - 1))$, so the last term in the following expression is strictly positive, while the preceding terms have nonnegative sum:
	\[
		\xi(0) = \tilde{u}_\mu(0)^{q - 1} \left( 1 - \mu^\nu \tilde{u}_\mu(0)^{p - q} \right) - 1 + \frac{d}{2} \tilde{u}_\mu(0)^{q - 1} \left( \frac{p - 1}{p + 1} \mu^\nu \tilde{u}_\mu(0)^{p - q} - \frac{q - 1}{q + 1} \right) > 0\,.
	\]
	
	Define $\theta := (p - 1)/(q - 1) > 1$ and
	\[
		\tilde{\xi}(z) := \frac{D_q}{2 (q + 1)} z - \frac{D_p \mu^\nu}{2 (p + 1)} z^\theta - 1,
	\]
	so that $\xi = \tilde{\xi} \circ \tilde{u}_\mu^{q - 1}$. Since $D_p > 0$ in the complementary region and $\mu>0$,
	\[
		\tilde{\xi}''(z) = -\frac{D_p \mu^\nu}{2 (p + 1)} \theta (\theta - 1) z^{\theta - 2} < 0\,, \qquad \forall\,z > 0\,.
	\]
	Thus $\tilde{\xi}$ is strictly concave on $(0, \tilde{u}_\mu(0)^{q - 1})$, with $\tilde{\xi}(0) = -1 < 0$ and $\tilde{\xi}(\tilde{u}_\mu(0)^{q - 1}) = \xi(0) > 0$. Therefore, $\tilde{\xi}$ admits a unique zero $z_P \in (0,\tilde{u}_\mu(0)^{q - 1})$, is negative before it, and is positive after it. Since $\tilde{u}_\mu(r)$ decreases strictly from~$\tilde{u}_\mu(0)$ to zero, there is a unique $r_P>0$ such that $\tilde{u}_\mu(r_P)^{q - 1}=z_P$. It follows that $\xi(r)$ is positive for $r < r_P$, vanishes at $r_P$, and is negative for $r > r_P$. Moreover, concavity and $\tilde{\xi}(z_P)=0$ imply
	\[
		\tilde{\xi}'(z) \geq \frac{\tilde{\xi}(z) - \tilde{\xi}(z_P)}{z - z_P} = \frac{\tilde{\xi}(z)}{z-z_P} > 0 \qquad\text{for } 0<z<z_P.
	\]
	Hence $\xi = \tilde{\xi} \circ \tilde{u}_\mu^{q - 1}$ is strictly decreasing on $(r_P,\infty)$.

	For a bounded nonnegative weak solution $u \in H^1(\R^d)$ of~\eqref{Eq_normalized_physical_equation}, the global Pohozaev identity~\cite{Pohozaev-65} reads
	\[
		(d - 2) \int_{\R^d} |\nabla u|^2 = 2 d \int_{\R^d} G_\mu \circ u,
	\]
	where
	\[
		G_\mu(s) \equiv G_{\mu,p,q}(s) := \int_0^s g_\mu(t) \dd t = \frac{|s|^{q + 1}}{q + 1} - \frac{|s|^{p + 1}}{p + 1} - \frac{\mu}{2} |s|^2
	\]
	is the primitive already used in~\cite[Section~3]{LewRot-20}. Applying this identity to $u_\mu$, rescaling by~\eqref{Eq_rescaled_profile}, and then eliminating the gradient term using~\eqref{Eq_normalized_Nehari} gives
	\[
		\frac{D_q}{q + 1} N_{q + 1} = 2 N + \frac{D_p}{p + 1} \mu^\nu N_{p + 1}.
	\]
	By the definition of $\xi$, this implies
	\[
		\int_0^\infty \tilde{u}_\mu(r)^2 \xi(r) r^{d-1} \dd r = 0.
	\]
	Hence $\mathcal{P}(0) = \mathcal{P}(\infty) = 0$. Since $\mathcal{P}'(r) = r^{d-1} \tilde{u}_\mu(r)^2 \xi(r)$ has the sign of $\xi(r)$, $\mathcal{P}$ increases strictly before $r_P$ and decreases strictly after $r_P$, and is positive at every finite $r > 0$.
\end{proof}

We now combine the positivity of $\mathcal{P}$ with the nodal properties of $V_\mu$ to show that $r_\mu < r_P$ and derive the required weighted integral inequality.
\begin{lemma}\label{Lem_region2_weighted_inequality}
	If $M'(\mu) = 0$ with $\mu > 0$, then $r_\mu < r_P$ and
	\[
		\int_0^\infty \mathcal{P}(r) \left(\frac{V_\mu}{\tilde{u}_\mu}\right)'(r) \dd r < 0.
	\]
\end{lemma}
\begin{proof}
	The sign change of $V_\mu$ at $r_\mu$, the strict decrease of $\tilde{u}_\mu$, and the orthogonality $\pscal{\tilde{u}_\mu}{V_\mu} = 0$ give
	\[
		\pscal{\tilde{u}_\mu^t}{V_\mu} = \int_{\R^d} \tilde{u}_\mu(x) V_\mu(x) \left(\tilde{u}_\mu(x)^{t - 1} - \tilde{u}_\mu(r_\mu)^{t - 1}\right) \dd x < 0\,, \qquad \forall\,t > 1\,.
	\]
	By the definition of $\xi$ and the same orthogonality,
	\[
		2 (q + 1) (p + 1) A \int_{\R^d} \tilde{u}_\mu V_\mu \xi > D_q \left[(p + 1) A - (q + 1) D_p\right] \pscal{\tilde{u}_\mu^q}{V_\mu} > 0\,.
	\]
	The strict first inequality follows from the identity~\eqref{Eq_region2_pairing}, since $D_p, A > 0$. For the last sign, $(q + 1) D_p - (p + 1) A = d (p - 1) (p - q) > 0$ and $\pscal{\tilde{u}_\mu^q}{V_\mu} < 0$ by the preceding moment inequality.

	If $r_P \leq r_\mu$, then $\xi(r_\mu) \leq 0$. By the signs of $\xi$ and its strict decrease on $(r_P, +\infty)$ established in Lemma~\ref{Lem_region2_Pohozaev_quantity}, we have $\xi(r) \geq \xi(r_\mu)$ before $r_\mu$ and $\xi(r) \leq \xi(r_\mu)$ after $r_\mu$. Together with the change of sign of $V_\mu$ from negative to positive and $\pscal{\tilde{u}_\mu}{V_\mu} = 0$, this would imply $\int_{\R^d} \tilde{u}_\mu V_\mu \xi < 0$, a contradiction. Thus $r_\mu < r_P$.

	It remains to establish the integral inequality. The quotient $V_\mu/\tilde{u}_\mu$ has a finite limit at infinity, as established in the proof of Lemma~\ref{Lem_region2_quotient_monotonicity}, and is continuous at the origin. Since $\mathcal{P}$ vanishes at both endpoints, the boundary terms vanish, while $\mathcal{P}'(r) V_\mu(r)/\tilde{u}_\mu(r) = r^{d-1} \tilde{u}_\mu(r) V_\mu(r) \xi(r)$ is integrable. Hence, integrating by parts, we obtain
	\[
		\int_0^\infty \mathcal{P}(r) \left(\frac{V_\mu}{\tilde{u}_\mu}\right)'(r) \dd r = -\frac1{|\mathbb{S}^{d-1}|} \int_{\R^d} \tilde{u}_\mu V_\mu \xi < 0\,. \qedhere
	\]
\end{proof}

We now have all the ingredients for our proof of Proposition~\ref{Prop_region2}.
\begin{proof}[Proof of Proposition~\ref{Prop_region2}]
	Fix $\mu \in (0, \mu_*(p, q))$ and suppose, for a contradiction, that $M'(\mu) = 0$. By Lemma~\ref{Lem_mass_derivative}, this is equivalent to $\pscal{\tilde{u}_\mu}{V_\mu} = 0$. Under this assumption, Lemma~\ref{Lem_radial_sign_properties} gives $V_\mu/\tilde{u}_\mu < 0$ before $r_\mu$, while Lemma~\ref{Lem_region2_quotient_monotonicity} gives $\left(V_\mu/\tilde{u}_\mu\right)' > 0$ after $r_\mu$. By Lemmas~\ref{Lem_region2_Pohozaev_quantity} and~\ref{Lem_region2_weighted_inequality}, $\mathcal{P} > 0$ everywhere, with $\mathcal{P}' > 0$ before $r_P > r_\mu$. Splitting the integral at~$r_\mu$ and integrating by parts on the left interval, recalling that $\mathcal{P}(0) = 0$ by its definition and $V_\mu(r_\mu) = 0$ by the definition of $r_\mu$, yields
	\[
		\int_0^\infty \mathcal{P}(r) \left(\frac{V_\mu}{\tilde{u}_\mu}\right)'(r) \dd r = -\int_0^{r_\mu} \mathcal{P}'(r) \frac{V_\mu(r)}{\tilde{u}_\mu(r)} \dd r + \int_{r_\mu}^\infty \mathcal{P}(r) \left(\frac{V_\mu}{\tilde{u}_\mu}\right)'(r) \dd r > 0\,,
	\]
	contradicting Lemma~\ref{Lem_region2_weighted_inequality}. Hence $M'$ never vanishes in the stated region. By~\eqref{Eq_no_zero_equivalence}, $M'(\mu) > 0$ throughout the existence interval.
\end{proof}

\bigskip

\textbf{AI statement:} ChatGPT (OpenAI, GPT-6 Luna) was used to assist with reviewing the mathematical proofs and copy-editing the manuscript. The author takes full responsibility for the accuracy and content of the article.

\end{document}